\documentclass[11pt]{article}
\usepackage{graphicx} % \documentclass[reqno,12pt]{amsart}

\usepackage[margin=1in]{geometry}

\usepackage{mathtools, amssymb, tikz, amsthm, amsmath}
\usetikzlibrary{calc}
\usepackage[pdfencoding=auto,psdextra]{hyperref}
\usepackage{dsfont}
\usepackage{mathabx,epsfig}
\usepackage{bbold}
\usepackage{faktor}
\usepackage{multicol}
\usepackage{wrapfig}
\usepackage{enumitem}
\setlist[enumerate,1]{label=(\roman*)}
\usepackage{fixmath}
\usepackage{thmtools}
\usepackage[dvipsnames]{xcolor}
\usepackage{comment}
\usepackage{cleveref}
\usepackage{tikz-cd}
\tikzset{vertex/.style={circle, minimum size=1pt, inner sep=1pt, fill}}

\usepackage[
    backend=biber,
    isbn=false,
    url=false,
    sorting=nyt,
    maxbibnames=8,
    style=alphabetic
]{biblatex}

{\theoremstyle{plain}
\newtheorem{theorem}{Theorem}[section]

\newtheorem{proposition}[theorem]{Proposition}
\newtheorem{lemma}[theorem]{Lemma}
\newtheorem{corollary}[theorem]{Corollary}
\newtheorem{question}[theorem]{Question}
}
{\theoremstyle{definition}
\newtheorem{definition}[theorem]{Definition}
\newtheorem*{definition*}{Definition}
\newtheorem{remark}[theorem]{Remark}
\newtheorem*{remark*}{Remark}

}

\newcommand{\conv}{\textnormal{conv}}

\newcommand{\Z}{\mathbb{Z}}
\newcommand{\R}{\mathbb{R}}

\newcommand{\trop}{\operatorname{trop}}
\newcommand{\lift}{\operatorname{Lift}}
\newcommand{\ver}{\operatorname{Vert}}

\title{Subdivisions of MV polytopes and permutohedra}
\author{Jonathan Boretsky, Kathlyn Dykes, Joel Kamnitzer}
\date{\today}

\begin{document}

\maketitle

\begin{abstract}
A Mirković-Vilonen polytope is the moment map image of an MV cycle in the affine Grassmannian.  It is a generalized permutohedron whose support function values (called BZ data) satisfy the tropical Plücker relations.  In this paper, we introduce an alternate characterization of MV polytopes based on active intervals.  These are sets of vertices whose convex hull is a translated scaled Bruhat interval polytope.  We prove that a generalized permutahedron is an MV polytope if and only if it admits a subdivision indexed by such active intervals.  In order to prove this result, we use that the BZ data of an MV polytope is a point in the positive tropical flag variety. Thus it defines a coherent subdivision of the permutahedron into Bruhat interval polytopes; these same Bruhat intervals are active in the corresponding MV polytope.

% \jb{Defines MV polytope using MV polytope, permutohedron vs GGMS, no mention of type A. I agree my last sentence is unnecessary. }

% Mirković–Vilonen (MV) polytopes are encoded combinatorially by Berenstein–Zelevinsky (BZ) data. BZ data satisfy the tropical Plücker relations, imposed by the geometry of the affine Grassmannian, together with additional inequalities ensuring the resulting polytope is geometrically realizable.  We introduce active intervals of an MV polytope, which are sets of vertices whose convex hull is a translated scaled Bruhat interval polytope. This generalizes the active diagonals of rank 2 MV polytopes. In type $A$, the tropical Plücker relations cut out the positive complete flag Dressian, so BZ data are points of the positive Dressian. We leverage the connection between the positive Dressian and coherent subdivisions of the permutohedron to show that a type $A$ GGMS polytope (that is, a generalized permutohedron) is an MV polytope if and only if the convex hulls of its active intervals subdivide it. We also show that, as a point of the positive Dressian, the BZ data induce the coherent subdivision of the permutohedron indexed by the same intervals. 
\end{abstract}

\section{Introduction}

\subsection{Mirković-Vilonen polytopes}

Let $ G $ be a semisimple complex algebraic group.  In \cite{jared}, Anderson introduced Mirković-Vilonen (MV) polytopes as moment map images of MV cycles in the affine Grassmannian of $ G^\vee$.  He explained how these polytopes could be used to carry out weight and tensor product multiplicity computations for $ G$.  In \cite{mvcycle}, the third author gave a precise combinatorial description of MV polytopes and connected them with Berenstein-Zelevinsky's parameterization \cite{BZ} of the canonical basis (which in turn was based on Lusztig's \cite{L}).  In particular this established a bijection between  MV polytopes and solutions to the Berenstein-Zelevinsky (BZ) tropical Pl\"ucker relations satisfying the edge inequalities.

MV polytopes are special cases of GGMS polytopes (which are also known in type A as generalized permutohedra).  The third author showed \cite{mvcycle} that a GGMS polytope is an MV polytope if and only if all of its 2-faces are rank 2 MV polytopes. 
%The property of being a rank 2 MV polytope is determined by tropical Pl\"ucker relations between coordinates associated with each of its edges. 
The goal of this paper is to give a new characterization of MV polytopes based on subdivisions.

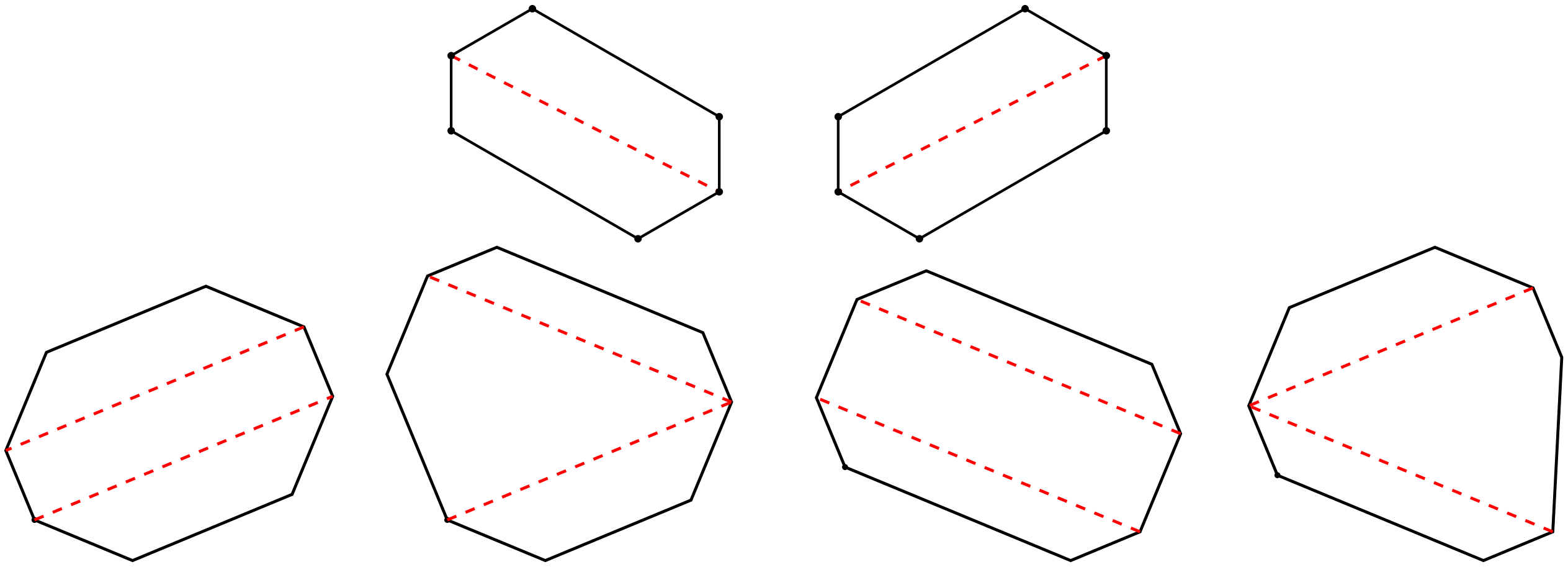
\begin{figure}
    \centering

\begin{tikzpicture}[scale=1, line width=0.9pt]

  % Variable scaling factor for the shift distance
  \pgfmathsetmacro{\shiftFactor}{1.3}

  % ---- Hexagon 1 (type 1: diagonal nA--D) ----
  \begin{scope}
  % Base Hexagon Vertices
  \coordinate (A) at (-0.866, 1.300);
  \coordinate (B) at ( 0.000, 1.800);   % mu (top)
  \coordinate (C) at ( 0.866, 1.300);
  \coordinate (D) at ( 0.866, 0.500);
  \coordinate (E) at ( 0.000, 0.000);   % 0 (bottom)
  \coordinate (F) at (-0.866, 0.500);

  % Shift direction vectors

  \coordinate (a2) at (-0.866, 0.500);

    % Calculate shifted positions relative to their base coordinates
    \coordinate (nB) at ($(B) + \shiftFactor*(a2)$);   
    \coordinate (nA) at ($(A) + \shiftFactor*(a2)$);   
    \coordinate (nF) at ($(F) + \shiftFactor*(a2)$);
    
    % Draw geometry
    \draw[thick] (nA) -- (nB) -- (C) -- (D) -- (E) -- (nF) -- cycle;
    \draw[dashed, red] (nA) -- (D);
    
    % Draw nodes
    \foreach \v in {nA,nB,C,D,E,nF} \fill (\v) circle (0.04);
  \end{scope}
 
  % ---- Hexagon 2 (type 2: diagonal nC--F) ----
  % Shift the entire coordinate system context
  \begin{scope}[xshift=3cm] 
    % Redefine local base positions to prevent coordinate bleeding from Hexagon 1
    \coordinate (A) at (-0.866, 1.300);
    \coordinate (B) at ( 0.000, 1.800);
    \coordinate (C) at ( 0.866, 1.300);
    \coordinate (D) at ( 0.866, 0.500);
    \coordinate (E) at ( 0.000, 0.000);
    \coordinate (F) at (-0.866, 0.500);
    \coordinate (a1) at ( 0.866, 0.500);

    % Calculate shifted positions locally
    \coordinate (nB) at ($(B) + \shiftFactor*(a1)$);   
    \coordinate (nC) at ($(C) + \shiftFactor*(a1)$);   
    \coordinate (nD) at ($(D) + \shiftFactor*(a1)$);
    
    % Draw geometry
    \draw[thick] (A) -- (nB) -- (nC) -- (nD) -- (E) -- (F) -- cycle;
    \draw[dashed, red] (nC) -- (F);
    
    % Draw nodes
    \foreach \v in {A,nB,nC,nD,E,F} \fill (\v) circle (0.04);  
  \end{scope}

\end{tikzpicture} \\ 

\begin{tikzpicture}[scale=0.8, line width=0.9pt]

  \pgfmathsetmacro{\shiftFactor}{1.3}
  % Shared symmetric octagon shape: V2=bottom(0), V6=top(mu), mirror-symmetric about x=0
  % (V1<->V3, V4<->V8, V5<->V7 are the mirror pairs)
  \def\coordoct{
    \coordinate (V1) at (-1.307, 0.541); %a2
  \coordinate (V2) at ( 0.000, 0.000);   % 0 / Vertex at the absolute bottom
  \coordinate (V3) at ( 0.924, 0.383); %a1
  \coordinate (V4) at ( 1.465, 1.689);
  \coordinate (V5) at ( 1.082, 2.613);
  \coordinate (V6) at (-0.224, 3.154);  
  \coordinate (V7) at (-1.148, 2.772);
  \coordinate (V8) at (-1.689, 1.465);

  }

\def\drawoct{
    \draw (V1)--(V2)--(V3)--(V4)--(V5)--(V6)--(V7)--(V8)--cycle;
    \foreach \v in {V1,...,V8} \fill (\v) circle (0.04);
}

  % ---- Type 1: diagonals V1--V4, V5--V8 ----
  \begin{scope}
    \coordoct
    \coordinate (a) at (V3);
    \coordinate (V3) at ($(V3) + \shiftFactor*(a)$);
      \coordinate (V4) at ($(V4) + \shiftFactor*(a)$);
        \coordinate (V5) at ($(V5) + \shiftFactor*(a)$);
          \coordinate (V6) at ($(V6) + \shiftFactor*(a)$);
    \drawoct
    \draw[dashed, red] (V1)--(V4);
    \draw[dashed, red] (V5)--(V8);
  \end{scope}

\pgfmathsetmacro{\shiftFactor}{1.1}
  % ---- Type 2: diagonals V1--V4, V4--V7 ----
  \begin{scope}[xshift=5.5cm]
  \coordoct
     \coordinate (a1) at (V3);
       \coordinate (a2) at (V1);
      \coordinate (V3) at ($(V3) + \shiftFactor*(a1)$);
      \coordinate (V4) at ($(V4) + \shiftFactor*(a1)$);
        \coordinate (V5) at ($(V5) + \shiftFactor*(a1)$);
        \coordinate (V6) at ($(V6) + \shiftFactor*(a1) + \shiftFactor*(a2)$);
         \coordinate (V7) at ($(V7) + \shiftFactor*(a1) + \shiftFactor*(a2)$);
 \coordinate (V8) at ($(V8) + \shiftFactor*(a1) + \shiftFactor*(a2) $);       
    \drawoct
    \draw[dashed,red] (V1)--(V4);
    \draw[dashed,red] (V4)--(V7);
  \end{scope}

  \pgfmathsetmacro{\shiftFactor}{1.3}
  % ---- Type 3 (mirror of type 1): diagonals V3--V8, V4--V7 ----
  \begin{scope}[xshift=12.5cm]
  \coordoct
      \coordinate (a) at (V1);
    \coordinate (V1) at ($(V1) + \shiftFactor*(a)$);
      \coordinate (V8) at ($(V8) + \shiftFactor*(a)$);
        \coordinate (V7) at ($(V7) + \shiftFactor*(a)$);
          \coordinate (V6) at ($(V6) + \shiftFactor*(a)$);
    \drawoct
    \draw[dashed,red] (V3)--(V8);  
    \draw[dashed,red] (V4)--(V7);
  \end{scope}

\pgfmathsetmacro{\shiftFactor}{1.1}
  % ---- Type 4 (mirror of type 2): diagonals V3--V8, V5--V8 ----
  \begin{scope}[xshift=18cm]
  \coordoct
       \coordinate (a1) at (V3);
       \coordinate (a2) at (V1);
      \coordinate (V1) at ($(V1) + \shiftFactor*(a2)$);
      \coordinate (V8) at ($(V8) + \shiftFactor*(a2)$);
        \coordinate (V7) at ($(V7) + \shiftFactor*(a2)$);
        \coordinate (V6) at ($(V6) + \shiftFactor*(a1) + \shiftFactor*(a2)$);
         \coordinate (V5) at ($(V5) + \shiftFactor*(a1) + \shiftFactor*(a2)$);
 \coordinate (V4) at ($(V4) + \shiftFactor*(a1) + \shiftFactor*(a2) $); 
    \drawoct
    \draw[dashed,red] (V3)--(V8);
    \draw[dashed,red] (V5)--(V8);
  \end{scope}

\end{tikzpicture}
    \caption{Decomposition of MV polytopes of types $ A_2 $ and $ B_2$.}
    %\jk{I will fix this figure the B2 ones are still not generic enough.}
    \label{fig:1}
\end{figure}

Already in \cite[\S 3.4]{mvcycle}, the third author observed that type $ A_2 $ and $ B_2 $ MV polytopes are subdivided into quadrilaterals by cutting along simple root directions, see Figure \ref{fig:1}.  Moreover, such decompositions were used by the third author and collaborators in order to define affine type rank 2 MV polytopes in \cite{rank2} (rather than generalizing the tropical Pl\"ucker relations). However, it is not obvious how to generalize such decompositions beyond rank 2. This raises the following question which we will answer in this paper for type A.

\begin{question}
    Do all MV polytopes admit subdivisions similar to the ones observed in rank 2?
\end{question}

In this paper, we will explain that the generalizations of these quadrilaterals are translated scaled Bruhat interval polytopes.

\subsection{Coherent subdivisions of permutohedra}
For the rest of this introduction, we work with $ G = SL_n$.  A \emph{Bruhat interval polytope} \cite{KW15,TW15} is the moment map image of
the closure of a Richardson variety in the complete flag variety \cite{Lus94,Rie99}.  Combinatorially,
viewing a permutation $ w \in \mathfrak{S}_n $ as the point
$ (w(1), \dots, w(n)) \in \mathbb{R}^n $, it is the convex hull of the
permutations lying in a Bruhat interval $ [u,v] \subset \mathfrak{S}_n$.  For the top-dimensional
Richardson variety, equivalently for the interval $ [\mathrm{id}, w_0] $, this
recovers the permutohedron.  Every Bruhat interval polytope is in particular a
generalized permutohedron \cite{TW15}, in the sense of \cite{Pos09,PRW08}.
%\jk{I would say that they are actually the moment map images of the Richardsons in the usual (complex) flag variety.} \jb{Just removed the words totally nonnegative in the first paragraph; don't think we lose much.}

There is a rich body of work on \emph{coherent} subdivisions of generalized
permutohedra into smaller generalized permutohedra
\cite{Spe08,HJJS09,BEZ21,JLLO23}.  A coherent subdivision of a polytope
$ P \subset \mathbb{R}^n $ is obtained by lifting each vertex of $ P $ to a
prescribed height in $ \mathbb{R}^{n+1} $, taking the convex hull of the lifted
vertices, and projecting the lower faces back down to $ \mathbb{R}^n $. By the work of the first author and collaborators \cite{BEW24}, the permutohedron can be coherently subdivided into smaller Bruhat interval polytopes and the set of height functions inducing such subdivisions is in bijection with the \emph{positive flag Dressian}, which is the positive tropical prevariety defined by the type $A$ three-term (incidence) Pl\"ucker relations.

Fix any point of the positive flag Dressian satisfying the edge inequalities of the previous section. Two constructions now apply.  On the
one hand, the point gives a height function on the permutohedron, and so induces a coherent subdivision
of the permutohedron into Bruhat interval polytopes.  On the other hand, it is
the Berenstein--Zelevinsky datum of an MV polytope.  In this paper, we will show that this MV polytope also has a subdivision into translated scaled Bruhat interval polytopes, given by the same Bruhat intervals.

\subsection{Active intervals}
Let $ P $ be a generalized permutohedron with vertex set $ (\mu_w)_{w \in S_n}$ and let $[u,v] \subset S_n $ be a Bruhat interval.  We say that $ [u,v] $ is \emph{active} in $P $ if there exist $ \lambda,\nu $ such that $$ \text{for $ w \in [u,v] $, $\mu_w = w \lambda +\nu $ and for $ w \notin [u,v] $, $ w \lambda +\nu$ lies ``outside'' $P $.}$$  See Definition \ref{def:active} for the precise definition.  In other words, the part of $ P $ given by $ [u,v] $ looks like a translated and scaled Bruhat interval polytope.  These are the generalization of the quadrilaterals from Figure \ref{fig:1}.

Our main results are the following.

\begin{theorem}
Let $ M_\bullet $ be a BZ datum with corresponding MV polytope $ P $.  Use $ M_\bullet $ to define a coherent subdivision of the permutohedron into Bruhat interval polytopes as above.  An interval $[u,v]$ is a face of a polytope in this subdivision if and only if $ [u,v] $ is an active interval in $ P $.
\end{theorem}

%Combined with the work the first author and collaborators, we deduce the following.

\begin{corollary}
    A generalized permutohedron is an MV polytope if and only if it admits a subdivision into translated scaled Bruhat interval polytopes indexed by active Bruhat intervals. 
\end{corollary}

    \begin{figure}
        \centering
        $\begin{tikzpicture}[scale=1.8]

\node[vertex] (SE) at (0, 0, 0, 0) [label=below:$e$] {};
\node[vertex] (S3) at (-1, 1,0, 0) [label=below:${s_3}$] {};
\node[vertex] (S2) at (1, 0, 0, -1)[label=below:${s_2}$] {};
\node[vertex] (S32) at (-1, 2,0, -1) [label=left:$s_3s_2$]{};
\node[vertex] (S23) at (1, 1,0, -2) [label=below left:$s_2s_3$]{};
\node[vertex] (S323) at (0, 2,0, -2) [label=below:$s_3s_2s_3$]{};
\node[vertex] (S1) at (0, 0,-1, 1)[label=left:${s_1}$] {};
\node[vertex] (S13) at (-1, 1,-1, 1)[label=below:$s_1s_3$]{};
\node[vertex] (S21) at (2, 0,-1, -1)[label=below:$s_2s_1$]{};
\node[vertex] (S321) at (-1, 3,-1, -1)[label=left:$s_3s_2s_1$]{};
\node[vertex] (S213) at (2, 1,-1, -2)[label=right:$s_2s_1s_3$]{};
\node[vertex] (S3231) at (0, 3,-1, -2) [label=above:$s_3s_2s_3s_1$] {};
\node[vertex] (S12) at (1, 0,-2, 1) [label=below:$s_1s_2$]{};
\node[vertex] (S132) at (-1, 2,-2, 1) [label=below:$s_1s_3s_2$]{};
\node[vertex] (S121) at (2, 0,-2, 0) [label=below right:$s_1s_2s_1$]{};
\node[vertex] (S1321) at (-1, 3,-2, 0) [label=above:$s_1s_3s_2s_1$]{};
\node[vertex] (S2132) at (2, 2,-2, -2) [label=right:$s_2s_1s_3s_2$]{};
\node[vertex] (S21321) at (1, 3,-2, -2) [label=right:$s_2s_1s_3s_2s_1$]{};
\node[vertex] (S123) at (1, 1,-3, 1) [label=below:$s_1s_2s_3$]{};
\node[vertex] (S1323) at (0, 2,-3, 1) [label=below:$s_1s_3s_2s_3$]{};
\node[vertex] (S1213) at (2, 1,-3, 0) [label=right:$s_1s_2s_1s_3$]{};
\node[vertex] (S12321) at (0, 3,-3, 0) [label=above:$s_1s_2s_3s_2s_1$]{};
\node[vertex] (S12132) at (2, 2,-3, -1) [label=right:$s_1s_2s_1s_3s_2$]{};
\node[vertex] (SW0) at (1, 3, -3, -1)[label=above:$w_0$] {};

\draw[thick] (SE) -- (S3) -- (S32) -- (S323) -- (S23) ;
\draw[thick, dotted] (SE) --  (S1) -- (S12) -- (S121); 
\draw[thick, dotted] (S1) -- (S13) -- (S3);
\draw[thick, dotted] (S13) -- (S132) -- (S1323) -- (S123);
\draw[thick] (S213) -- (S2132) -- (S12132) -- (S1213) -- (S121) -- (S21) -- (S2) -- (SE);
\draw[thick] (S2) -- (S23) -- (S213) -- (S21);
\draw[thick, dotted] (S12) -- (S123) -- (S1213);
\draw[thick] (S32) -- (S321) -- (S1321) -- (S12321) -- (SW0) -- (S12132) ;
\draw[thick] (S323) -- (S3231) -- (S321);
\draw[thick, dotted] (S132) -- (S1321);
\draw[thick] (S3231) -- (S21321) -- (S2132);
\draw[thick] (S21321) -- (SW0);
\draw[thick, dotted] (S1323) -- (S12321);

\draw[thick] (S2) -- (S32);
\draw[thick, draw=black, fill=blue, fill opacity=0.1] (S1.center) -- (S21.center) -- (S213.center) -- (S3231.center) -- (S321.center) -- (S13.center) -- cycle;
\draw[thick, draw=black, fill=purple, fill opacity=0.2] (S3231.center) -- (S213.center) -- (S1213.center) -- (S12321.center) -- (S3231.center);
\draw[thick] (S12) -- (S132);
\draw[thick, draw=black, fill=yellow, fill opacity=0.2] (S2.center) -- (S32.center) -- (S321.center) -- (S21.center) -- (S2.center);
\draw[thick] (S12) -- (S132);
\draw[thick, draw=black, fill=orange, fill opacity=0.2] (S12.center) -- (S132.center) -- (S1321.center) -- (S121.center) -- (S12.center);
\draw[thick] (S12) -- (S132);
\draw[thick, draw=black, fill=red, fill opacity=0.2] (S1321.center) -- (S121.center) -- (S21.center) -- (S321.center) -- (S1321.center);
\draw[thick] (S12) -- (S132);
\draw[thick, draw=black, fill=pink, fill opacity=0.2] (S12321.center) -- (S1321.center) -- (S121.center) -- (S1213.center) -- (S12321.center);
\draw[thick] (S12) -- (S132);

\end{tikzpicture}$
        \caption{The subdivision of an A3 MV polytope into translated scaled Bruhat interval polytopes.}
        \label{fig:A3}
    \end{figure}
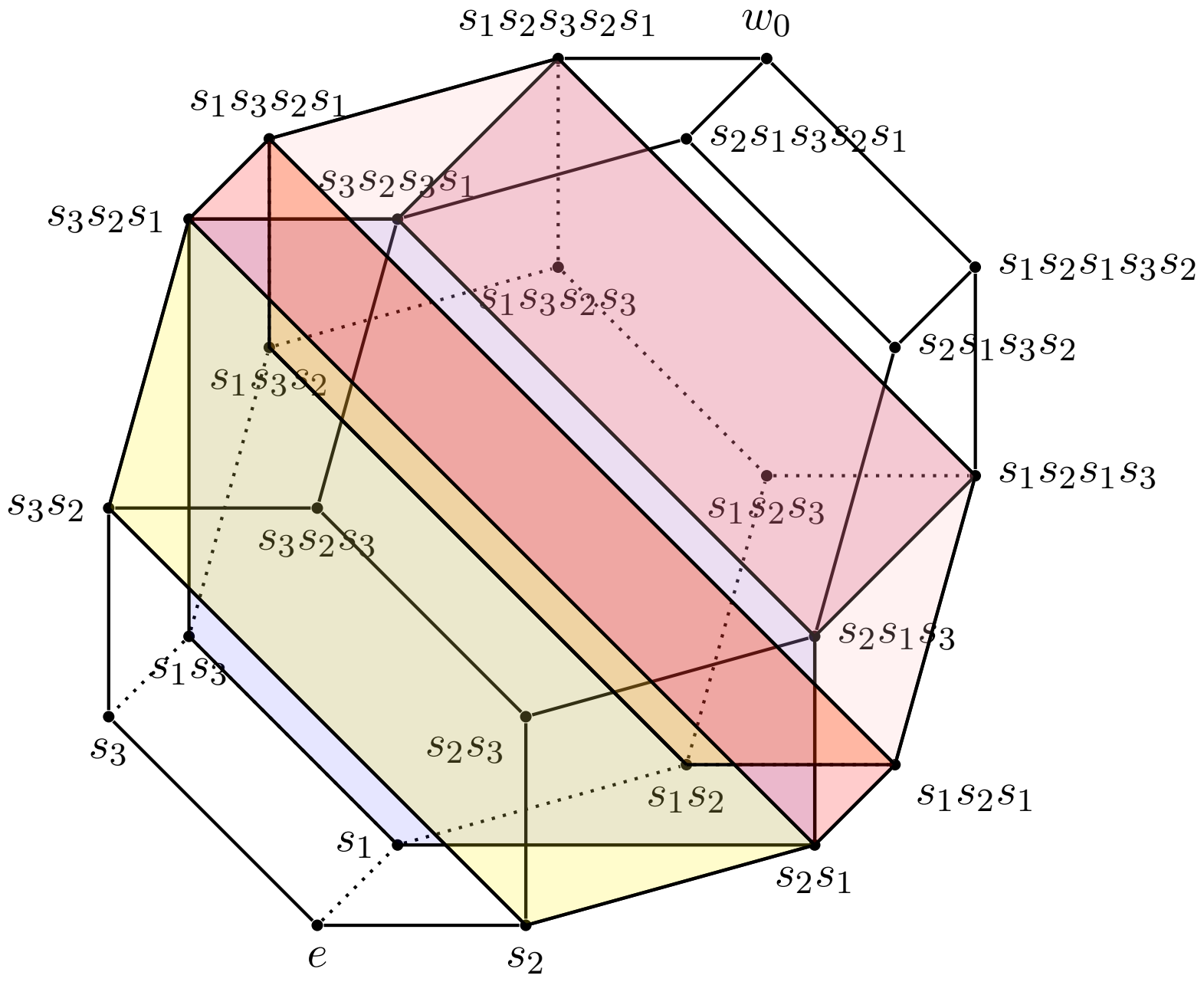

\subsection{Future directions}
Besides their appearance as moment map images of Mirković-Vilonen cycles, MV polytopes also arise naturally as Harder-Narasimhan polytopes of generic preprojective algebra modules \cite{mvaffine} and as character polytopes of simple KLR modules \cite{Tingley-Webster}.  It would be very interesting to understand the meaning of these subdivisions from any of these three perspectives.

The results of this paper are only proved in the case of type A MV polytopes and so it would be nice to generalize to any finite type.  From the arguments in the paper it is clear that this can be done, once the work of \cite{BEW24} is extended to any finite type.

\subsection*{Acknowledgements}
We would like to thank Pierre Baumann and Lauren Williams for very helpful discussions.

\section{Active intervals in MV polytopes}
\subsection{GGMS polytopes}
Let $ (X, \Phi, X^\vee, \Phi^\vee) $ be a root system.

%\jk{I wrote this for general root systems, and then we can specialize to type A later.  Unlike usual, I didn't specify that MV polytopes have integral vertices and similarly that the BZ data is not necessarily integral, since in our situation, it seems more natural to allow arbitrary reals.}

Let $ X_\R = X \otimes_\Z \R$ and $ X^\vee_\R = X^\vee \otimes_\Z \R$.  The root hyperplanes determine a fan in $X^\vee_\R$ called the \emph{Weyl fan}.  A polytope $ P \subset X_\R $ is called a \emph{GGMS polytope} if its dual fan is a coarsening of the Weyl fan.  Equivalently, a GGMS polytope is a polytope whose edges point in root directions $\alpha_i$; more precisely if $ P $ is a GGMS polytope, then there is a surjective map $ W \rightarrow \mathrm{Vert}(P)$, written $ w \mapsto \mu_w $ such that $ \mu_{w} - \mu_{s_i w} \in \R_{\ge 0} \alpha_i$ whenever $ s_i w > w $.

Equivalently, we can characterize GGMS polytopes in terms of their defining hyperplanes. Recall that a chamber weight is an element of the set $ \Gamma = \cup_i W \omega_i $ of Weyl orbits of fundamental coweights.  A collection $ M_\bullet = (M_\gamma)_{\gamma \in \Gamma} \in \R^\Gamma$ is called a \emph{hyperplane datum} if it satisfies the \emph{edge inequalities}, i.e. for all $ w\in W, i \in I $, we have
$$
M_{ws_i \omega_i} + M_{w \omega_i} + \sum_{j \ne i} a_{ij} M_{w \omega_j} \le 0,
$$
where $a_{i,j}=\langle \alpha_i^\vee,\alpha_j\rangle$ is an entry of the Cartan matrix. By \cite[Prop 2.2]{mvcycle}, we have the following characterization.
\begin{proposition} \label{pr:GGMS}
Let $ P $ be a GGMS polytope with vertex set $ \mu_\bullet $.  Then we can define $ M_\bullet $ by $ M_{w \omega_i} = \langle \mu_w, w \omega_i \rangle $.  This determines a hyperplane datum.

Conversely, given a hyperplane datum $ M_\bullet$, we can define a polytope by
$$
P = \{ x \in X_\R : \langle x, \gamma \rangle \ge M_\gamma \text{ for all $ \gamma \in \Gamma$} \}
$$
This is a GGMS polytope.

Together this defines a bijection between GGMS polytopes and hyperplane data.
\end{proposition}

\subsection{Weyl polytopes and MV polytopes}
Among the GGMS polytopes, the simplest are the Weyl polytopes.  A \emph{Weyl polytope} is a polytope of the form $ P = \conv(W\lambda)$ for some $ \lambda \in X_\R$.  If $ \lambda = \rho$, we call the resulting polytope the \emph{permutohedron}.  We can think of a Weyl polytope as a ``scaled permutohedron'', where the different root directions have differing scaling factors.

Generalizing Weyl polytopes, we can consider \emph{Bruhat interval polytopes}.  These are defined as $ \conv( w \rho : w \in [u,v]) $ where $[u,v] \subset W $ is an interval in the strong Bruhat order.  We will also be interested in \emph{scaled Bruhat interval polytopes}, which are defined by $ \conv (w \lambda : w \in [u,v])$ for some $ \lambda \in X_\R$.  
% In type A, Tsukerman-Williams \cite{TW15} showed that Bruhat interval polytopes are GGMS polytopes.

% \begin{remark}
%     An analogue of this result in other types would be helpful for generalizing the work in this paper. Partial progress towards such a result has been made \cite{Dykes}, but we do not know of a general result along these lines. 
% \end{remark}

% \jk{We don't actually use that the Bruhat interval polytopes are GGMS polytopes, so I don't think that this remark is good.}
 
Another class of GGMS polytopes are the MV polytopes, which were studied by the third author in \cite{mvcycle}.  A hyperplane datum $ (M_\gamma)_{\gamma \in \Gamma} $ is called a \emph{BZ datum} if it satisfies the \emph{BZ tropical Pl\"ucker relations}.  There is one BZ tropical Pl\"ucker relation for each $ w \in W, i, j \in I $ such that $ w s_i > w , w s_j > w $, and $\langle \alpha_i^\vee, \alpha_j \rangle \ne 0 $.  These relations are complicated in general, so we restrict our attention to a special case of them which suffices for our purposes. If $  \langle \alpha_i^\vee, \alpha_j \rangle= \langle \alpha_j^\vee, \alpha_i \rangle= -1$, this relation is
$$
M_{w s_i \omega_i} + M_{w s_j \omega_j} = \min(M_{w \omega_i} + M_{w s_i s_j \omega_j}, M_{w s_j s_i \omega_i} + M_{w \omega_j})
$$
An \emph{MV polytope} is a GGMS polytope whose hyperplane datum is a BZ datum.  The third author \cite{mvcycle} showed that these polytopes are moment map images of MV cycles using valuations of minors as constructible functions on the affine Grassmannian $ G^\vee(\mathbb C((t)))/ G^\vee(\mathbb C[[t]])$, explaining the appearance of tropical Pl\"ucker relations. 

\subsection{Active intervals} 
The following is the key definition of this paper.
\begin{definition} \label{def:active}
    Let $ P $ be a GGMS polytope with vertex set $(\mu_w)_{w \in W}$.  Let $ [u,v] \subset W $ be an interval in the strong Bruhat order.  We say that an interval $[u,v] $ is \emph{active} in $ P $ if there exist $ \lambda, \nu \in X_\R $ such that
\begin{enumerate}
    \item for all $ w \in [u,v]$, we have $\mu_w = w \lambda + \nu$,
    \item for all $ w \notin [u,v] $, we have $ \langle \mu_w - w\lambda - \nu, w \rho \rangle > 0 $.
\end{enumerate}

\end{definition}

Part (i) of this definition says that for all vertices in the interval $[u,v]$, the polytope $ P $ coincides with a translated Weyl polytope (the shift is given by the vector $\nu$).  Part (ii) of this definition says that for vertices outside this interval, the ``predicted vertex'' $ w\lambda + \nu$ lies below $ \mu_w $ with respect to the direction $ w\rho $.  From the structure of GGMS polytopes, we can see that the entire polytope $ P $ lies above $ \mu_w $ with respect to the direction $w\rho$.  So we can view (ii) as saying that $ w \lambda + \nu $ is outside of $ P $ and in fact is separated from $P $ by a hyperplane perpendicular to $ w\rho$.

Note that this condition is quite restrictive; in a generic GGMS polytope the active intervals will be very small; for example there will be none of full rank, that is, of dimension equal to the dimension of the polytope.  On the other hand, for a Weyl polytope, the entire Weyl group is an active interval.

%\jk{we could drop either one of the preceeding paragraphs} \jb{In my mind, the second one is saying something much more intuitive than the first one. }

\subsection{Active diagonals}
In \cite{rank2}, the third author and co-authors introduced the notion of ``active diagonals'' to formalize what we observed in Figure \ref{fig:1}.  Our notion of active intervals is in some sense a generalization of this concept, as we will now explain.

Assume now that we have a rank 2 root system.  In particular, the Weyl group $ W $ is a rank 2 Coxeter group with two generators $ I = \{ 1, 2\}$.  We will make use of a notation from \cite{rank2}; we write $ w \mapsto \overline w $ for the Weyl group automorphism given by $ s_1 \mapsto s_2,\ s_2 \mapsto s_1$.  This automorphism corresponds to a reflection of a GGMS polytope in the ``vertical axis''.

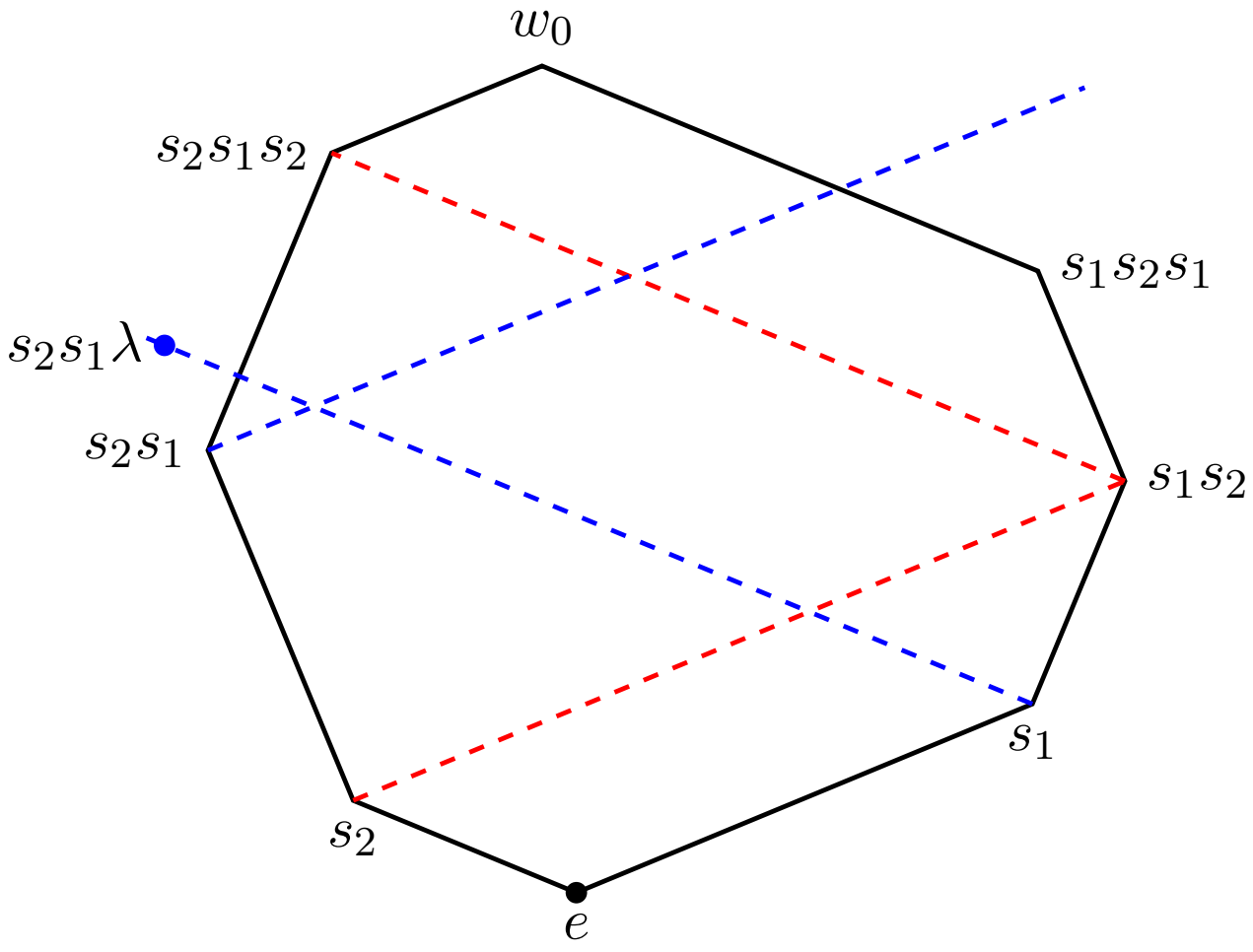
\begin{figure}
    \centering
\begin{tikzpicture}[scale=1.8, line width=0.9pt]
\coordinate (r1) at (1.307, 0.541);
\coordinate (r2) at (-0.924, 0.382);

\def\drawoct{
    \draw (V1)--(V2)--(V3)--(V4)--(V5)--(V6)--(V7)--(V8)--cycle;
    \foreach \v in {V1,...,V8} \fill (\v) circle (0.04);
}

\pgfmathsetmacro{\a}{1.3}
\pgfmathsetmacro{\b}{0.9}
\pgfmathsetmacro{\c}{0.6}
\pgfmathsetmacro{\d}{2}
\pgfmathsetmacro{\e}{2*\c + \d - \a - \b}

  % ---- Type 2: diagonals V1--V4, V4--V7 ----
\coordinate (V1) at (0,0);
\coordinate (V2) at ($(V1) + \a*(r1)$);
\coordinate (V3) at ($(V2) + \b*(r1) + \b*(r2)$);
\coordinate (V4) at ($(V3) + \c*(r1) + \c*(r2) + \c*(r2)$);
\coordinate (V5) at ($(V4) + \d*(r2)$);
\coordinate (V8) at ($(V1) + \b *(r2)$);
\coordinate (V7) at  ($(V8) + \e*(r1) + \e*(r2) + \e*(r2)$);
\coordinate (V6) at ($(V5) - \c*(r1)$);
 
    \drawoct
    \draw[dashed,red] (V8)--(V3);
    \draw[dashed,red] (V3)--(V6);
    \node[below] at (V1) {$ e $} ;
    \node[below] at (V2) {$ s_1$} ;
    \node[below] at (V8) {$ s_2$} ;
      \node[left] at (V7)  {$ s_2 s_1$} ;
    \node[left] at (V6) {$ s_2 s_1 s_2$} ;
    \node[above] at (V5) {$ w_0$} ;
    \node[right] at (V4) {$ s_1s_2 s_1$} ;
    \node[right] at (V3) {$ s_1 s_2$} ;
    \draw[dashed,blue] (V2) -- ($(V2)+3.6*(r2)$) ;
      \draw[dashed,blue] (V7) -- ($(V7)+2.5*(r1)$) ;
\fill[blue] ($(V8) + \a*(r1) + \a*(r2) + \a*(r2)$) circle (0.04);
    \node[left] at ($(V8) + \a*(r1) + \a*(r2) + \a*(r2)$) {$ s_2 s_1 \lambda$};
\end{tikzpicture}
    \caption{A B2 MV polytope with vertices labelled.  In this polytope, the diagonals $(s_2, s_1s_2)$ and $(s_1s_2, s_2s_1s_2)$ are active and the intervals $[e, s_1s_2] $ and $[s_2, s_2s_1s_2] $ and $[s_1s_2, w_0] $ are active.  We marked the ``predicted'' vertex $ s_2s_1 \lambda$ where $ \lambda $ is chosen for active interval $[e, s_1s_2]$.}
    \label{fig:B2active}
\end{figure}

Let $ P $ be a GGMS polytope with vertices $ \mu_\bullet $.  Let $\{ i,j \} = \{1,2\}$.  Let $ w \in W $ with $ s_i w > w $.  We say that $ (w, s_i w) $ is an \emph{active diagonal} if 
\begin{enumerate}
    \item $ \mu_w - \mu_{s_iw} \in \R \alpha_i$ 
    \item $ \langle \mu_{\overline w} - \mu_{s_j \overline{w}}, \omega_i \rangle \ge 0 $
\end{enumerate}
%Note that the choice of $ s_1 $ rather than $ s_2 $ here is arbitrary. 

The second condition means that the line parallel to $ \alpha_j $ through the point $ \mu_{\overline w} $ passes above the vertex $ \mu_{s_j \overline w}$.

\begin{theorem}\label{thm:activediagonals}
    Suppose that $ [w, s_iw] $ is an active interval.  Then $ (w, s_iw) $ is an active diagonal.
\end{theorem}

\begin{proof}
Since $ [w, s_iw] $ is an active interval, there exist $ \lambda, \nu $ such that 
$$ \mu_w = w \lambda + \nu \quad \mu_{s_i w} = s_i w \lambda + \nu$$
In particular, this implies that 
$$ \mu_w -  \mu_{s_i w} = w\lambda - s_i w\lambda = \langle w\lambda, \alpha_i^\vee \rangle \alpha_i
$$
and so the first part of the definition follows immediately.

Now, we consider the vertices $ \overline w, s_j \overline w$.  We have
$$
\mu_{\overline w} - \mu_{s_j \overline w} = \mu_{\overline w} - (\overline w \lambda + \nu) - (\mu_{s_j \overline w} - (s_j \overline w \lambda + \nu) ) + \overline w  \lambda - s_j \overline w \lambda  
$$
and thus
\begin{equation} \label{eq:active}
\langle \mu_{\overline w} - \mu_{s_j \overline{w}}, \omega_i \rangle = \langle \mu_{\overline w} - (\overline w \lambda + \nu), \omega_i \rangle +  \langle s_j \overline w \lambda + \nu - \mu_{s_j \overline w}, \omega_i \rangle
\end{equation}

We begin by showing that $\langle \mu_{\overline w} - (\overline w \lambda + \nu), \omega_i \rangle\geq 0$. Note that $ s_i w = \overline w s_k $ for some $ k$ and $ s_i w > \overline w $.  Hence, since $ P$ is a GGMS polytope, $ \mu_{\overline w} - \mu_{s_i w} = r \beta $, where $ \beta = \overline w \alpha_k $ is a positive root. Also, we can write $ \overline w \lambda - s_i w \lambda = l \beta $ where $ l = \langle \lambda, \alpha_k^\vee \rangle $.  Thus, 
$$\mu_{\overline w} - (\overline w \lambda + \nu) = \mu_{\overline w} - \mu_{s_i w} + s_i w \lambda + \nu - (\overline w \lambda + \nu) = (r-l) \beta$$
Hence by the definition of active interval, we see that 
$$
0 \leq \langle \mu_{\overline w} - (\overline w \lambda + \nu), \overline w \rho \rangle = (r-l) \langle \beta, \overline w \rho \rangle 
$$
Since $ \langle \beta, \overline w \rho \rangle = \langle \alpha_k, \rho \rangle = 1$, we see that $ r - l \ge 0 $.  Thus
$$
\langle \mu_{\overline w} - (\overline w \lambda + \nu), \omega_i \rangle = (r-l) \langle \beta, \omega_i \rangle \ge 0.
$$
One can similarly prove that $\langle s_j \overline w \lambda + \nu - \mu_{s_j \overline w}, \omega_i \rangle \ge 0 $. Thus both terms on the right hand side of (\ref{eq:active}) are nonnegative and we conclude that $ \langle \mu_{\overline w} - \mu_{s_j \overline{w}}, \omega_i \rangle \ge 0 $ as desired.
\end{proof}

\subsection{Restriction to type A}
We now specialize to the case of a root system of type $ A_{n-1} $. In this case, 
$$ X_\R = \R^n_0 := \{(x_1, \dots, x_n) : x_1 + \cdots + x_n = 0 \} $$  
Moreover, $ \Gamma $ is naturally in bijection with the set of non-empty proper subsets of $ [n]$, via the map $ w \omega_i \mapsto  \{w(1), \dots, w(i)\} $. Thus in this case, we will regard a hyperplane datum $ M_\bullet $ as being indexed by such subsets.  From this perspective, the edge-inequality is called the \textit{supermodular inequality} and can be written as
$$
M_{S \cup T }  + M_{S \cap T} \ge M_S + M_T
$$
for all $ S, T \in \Gamma $ with $ |S| = |T| $ and $ |S \cap T | = |S | - 1 $. With this in mind, Proposition \ref{pr:GGMS} is equivalent to Theorem 12.3 in \cite{Aguiar-Ardila}.  

Also in this case, we can rewrite the tropical Pl\"ucker relations as follows.  For all $ S \subseteq [n]$ and $ a, b, c \in [n] \setminus S$ such that $ a < b < c$, we have the tropical Pl\"ucker relation
\begin{equation}\label{eq:MVtroppluck}
M_{S \cup \{b\}} + M_{S \cup \{a,c\}} = \min(M_{S \cup \{a,b\}} + M_{S \cup \{c\}}, M_{S \cup \{b,c\}} + M_{S \cup \{a\}})
\end{equation}

We note that the MV polytope defined by a BZ datum $M_\bullet$ can be written as 
$$
P = \{ x \in \R^n_0 : \sum_{i \in S} x_i \ge M_S \text{ for all $ S \in \Gamma $} \}
$$

Finally, to simplify notation for the rest of the paper we will define $ \rho = (n, \dots, 1) $ so that the permutohedron is
$$
\Pi_n = \conv(S_n \rho) = \conv((w(n), \dots, w(1)) : w \in S_n)
$$
Note that this is a slight abuse, since $ \Pi_n $ does not live in $ \R^n_0 $, which is the vector space where our MV polytopes live, but this will not pose any problems in what follows.

\section{The flag Dressian and the tropical flag variety}\label{sec:tropical}

The tropical complete flag variety arises as a tropical version of the complete flag variety
$\mathrm{Fl}_n$.  Throughout, we use the \emph{min} convention, so that the
tropical semiring is $(\mathbb{R}\cup\{\infty\},\min,+)$.  We will write
polynomials as $f(\mathbf{x})=\sum_{\alpha\in A} c_\alpha \mathbf{x}^\alpha$
for some finite $A\subset \mathbb{N}^n$, where each $0\neq c_\alpha\in\mathbb{R}$ and
$\mathbf{x}^\alpha=x_1^{\alpha_1}\cdots x_n^{\alpha_n}$.  The \emph{tropical
solutions} of $f$ is the set
\[
V(\trop f) := \left\{\mathbf{y}\in(\mathbb{R}\cup\{\infty\})^n \;\middle|\;
\min_{\alpha\in A}(\mathbf{y}\cdot\alpha)\textnormal{, if finite, is achieved
by at least two different }\alpha\in A\right\}.\]

We give a brief motivation for this definition. Consider the field $\mathcal{C}\coloneqq\mathbb{C}\{\{t\}\}$ of Puiseux series. Let $\operatorname{val}$ be the \textit{valuation} which maps a Puiseux series to its lowest-order exponent, with $\operatorname{val}(0)=\infty$. Note that if $\mathbf{x}\in\mathcal{C}^n$ satisfies $f(\mathbf{x})=0$, then the coordinate-wise valuation of $\mathbf{x}$
is a tropical solution of $f$. In fact, if $\mathcal{S}$ is the set of solutions to $f$ over $\mathcal{C}^n$, then $\mathbf{y}$ is a tropical solution to $f$ if and only if it lies in the closure of the coordinate-wise valuations of the points in $\mathcal{S}$. The closure accounts for the fact that Puiseux series are limited to rational exponents.
% The tropicalization of the complete flag variety, $\mathrm{TrFl}_n$, is the
% image under coordinate-wise valuation of the points of $\mathrm{Fl}_n(\mathcal{C})$,
% the complete flag variety defined over the complex Puiseux series.  It is
% equivalently the set of points satisfying the tropicalization of every
% polynomial in the ideal which cuts out the complete flag variety, known as the
% incidence-Pl\"ucker ideal.

% The tropical complete flag variety admits a nonnegative part,
% $\mathrm{TrFl}^{\geq 0}_n$.  This can be described in two equivalent ways.  On
% the one hand, 
Positive Puiseux series, denoted $\mathcal{R}_+\subseteq \mathcal{C}$, are those whose leading coefficient is a positive real number. The positive tropical solutions to a polynomial are then the closure of the coordinate-wise valuations of $\mathcal{S}\cap \mathcal{R}_+^n$. Alternatively, we can describe positive tropical solutions combinatorically: fix a polynomial
$f(\mathbf{x})=\sum_{\alpha\in A_1} c_\alpha \mathbf{x}^\alpha
-\sum_{\beta\in A_2} d_\beta \mathbf{x}^\beta$, where
$A_1,A_2\subset\mathbb{N}^n$, each $c_\alpha>0$, and each $d_\beta>0$.  The
positive tropical solutions of $f$ are
\[ V(\trop^+ f) := \left\{\mathbf{y}\in\mathbb{R}^n \;\middle|\;
\min_{\alpha\in A_1}(\mathbf{y}\cdot\alpha)=\min_{\beta\in A_2}(\mathbf{y}\cdot\beta)
\textnormal{, if either is finite}\right\}.\]

Given a variety $Y \subset \mathbb A^n_\R$, we define its tropicalization to be the set of common tropical solutions to all polynomials in $I(Y) \subset \R[x_1, \dots, x_n]$. 
Equivalently, this is the closure of the coordinate-wise valuation of all points in $Y(\mathcal{C})$, the $\mathcal{C}$ points of the variety. Similarly, we define its positive tropicalization to be the set of common positive tropical solutions to all polynomials in $I(Y)$. Equivalently, this is the closure of the coordinate-wise valuation of all points in $Y(\mathcal{R}_+)$. So we write:
$$ \trop Y := \bigcap_{f \in I(Y)} V(\trop f) \quad \trop^+ Y := \bigcap_{f \in I(Y)} V(\trop^+ f) $$ 
More generally, given any set $ A \subset \R[x_1, \dots, x_n] $, we can define
$$ V(\trop A) := \bigcap_{f \in A} V(\trop f) \quad V(\trop^+ A) := \bigcap_{f \in A} V(\trop^+ f) $$ 
Unlike in usual algebraic geometry, $ V(\trop A) $ does not only depend on the ideal generated by $ A $; for this reason, we call $ V(\trop A) $ a \textit{tropical prevariety} and $V(\trop^+ A)$ a \textit{positive tropical prevariety}.

Now, we consider the flag variety $ \mathrm{Fl}_n $ in its Pl\"ucker embedding, $$ \mathrm{Fl}_n \subset \prod_{i=1}^{n-1} \mathbb P(\bigwedge^i \R^n)$$ and we can consider the multi-cone over the flag variety as a subscheme of $ \prod_i \bigwedge^i \R^n = \R^\Gamma$.

\begin{definition}
    The \textit{tropical complete flag variety} $\mathrm{TrFl}_n=\trop(\mathrm{Fl}_n)$ and \textit{positive tropical complete flag variety} $\mathrm{TrFl}_n^{> 0}=\trop^+(\mathrm{Fl}_n)$ are the tropicalization and positive tropicalization, respectively, of the cone over the flag variety $\mathrm{Fl}_n$. Both are subsets of $\R^\Gamma$.
\end{definition}

% The definition in terms of tropical solutions is difficult to check.  In
% particular, if $\mathcal{P}$ generates the incidence-Pl\"ucker ideal, there is
% no guarantee that the common tropical solutions of the polynomials in
% $\mathcal{P}$ equal the tropical complete flag variety.  However, in the
% nonnegative setting, the situation is simpler.

One can show that the tropical complete flag variety describes \textit{realizable} valuated flag matroids \cite{BEZ21}. It is natural to ask for a similar tropical structure that accounts for \textit{all} valuated flag matroids.

%\jk{Instead of ``matroids'' should this be ``flag matroids''? And why ``pre-variety''?} \jb{Yes, definitely flag matroids. I don't know what the prefix pre means here etymologically, but prevariety is a word from the tropical geoemtry literature to describe the common solutions to a set of polynomials (as opposed to the common solutions to an ideal generated by those polynomials)}

Let $\mathcal{P}_{3P} \subset \R[x_S : S \in \Gamma]$ consist
of the three-term Pl\"ucker relations

\begin{equation}\label{eq:3termplucks}
x_{S\cup\{a,c\}}x_{S\cup\{b\}}=x_{S\cup\{a,b\}}x_{S\cup\{c\}}
+x_{S\cup\{b,c\}}x_{S\cup\{a\}},\end{equation}
for all $ S \subseteq [n]$ and $ a, b, c \in [n] \setminus S$ such that $ a < b < c$. 
% These do not literally (algebraically)
% generate the incidence-Pl\"ucker ideal, but they suffice to determine $ \mathcal{R}_+^n\cap \mathrm{Fl}_n(\mathcal{C})$.

\begin{definition}
    The \textit{complete flag Dressian} $\mathrm{FlDr}_n=V(\trop \mathcal{P}_{3P})$ and positive complete
flag Dressian $\mathrm{FlDr}^{> 0}_n=V(\trop^+ \mathcal{P}_{3P})$ are the tropical
prevariety and positive tropical prevariety, respectively, of the three-term Pl\"ucker relations.   
\end{definition}

Note that the positive tropicalization of \Cref{eq:3termplucks} is precisely the relation in \Cref{eq:MVtroppluck}. Thus the set of BZ data (which index MV polytopes) is the subset of the positive complete flag Dressian defined by the edge inequalities.

 The complete flag Dressian and positive complete flag Dressian were first studied in \cite{BEZ21} and \cite{Bor22,JLLO23}, respectively. There are many non-realizable valuated matroids, so the complete flag Dressian is larger than the tropical complete flag variety. However, when we restrict to the positive setting, this distinction disappears: 

\begin{theorem}[\cite{Bor22}]
    The positive complete flag Dressian equals the positive tropical complete flag variety.
\end{theorem}

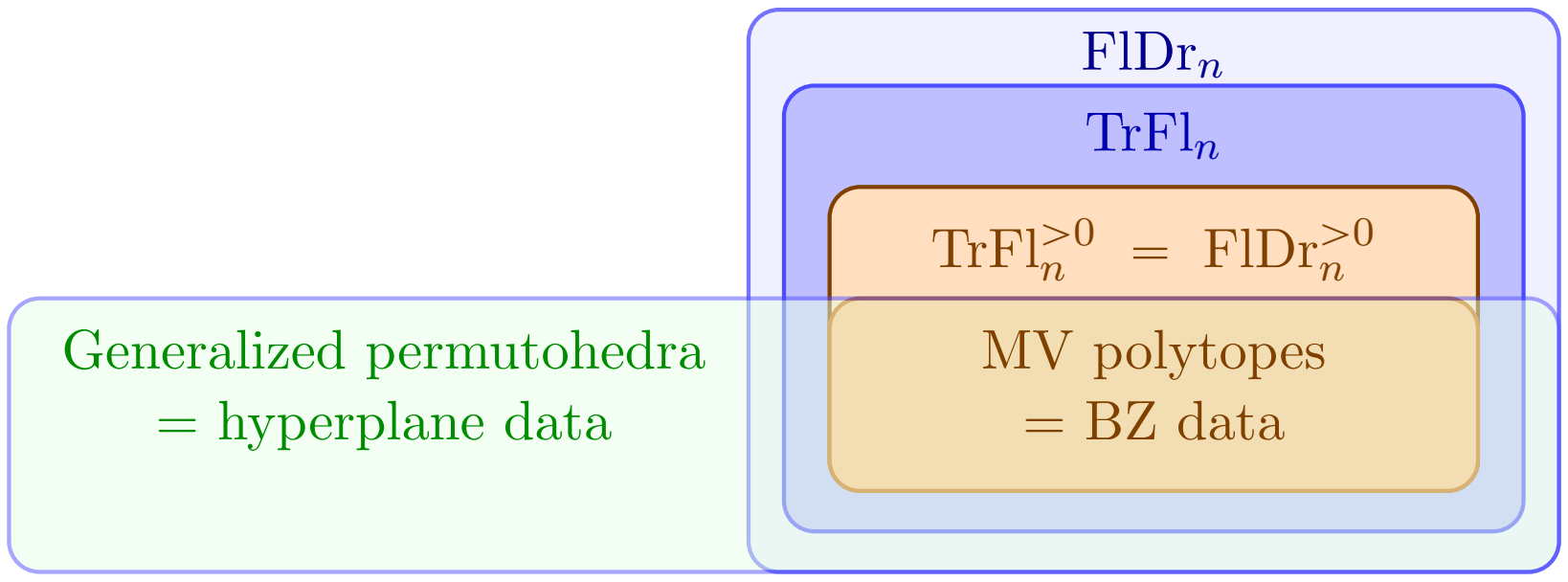
\begin{center}
    
\begin{tikzpicture}[
  every node/.style={inner sep=0pt, anchor=north},
  region/.style={rounded corners=6pt, thick}, scale=0.7
]
  % outer: complete flag Dressian
  
  \fill[region, blue!6, draw=blue!55] (0.3,0.1) rectangle (8.3,5.65);
  \node[blue!55!black] at (4.3,5.45) {$\mathrm{FlDr}_n$};

  % middle: tropical complete flag variety
  \fill[region, blue!25, draw=blue!70] (0.65,0.5) rectangle (7.95,4.9);

  \node[blue!70!black] at (4.3,4.65) {$\mathrm{TrFl}_n$};

  % inner: the positive parts, which coincide
  \fill[region, orange!25, draw=orange!50!black] (1.1,0.9) rectangle (7.5,3.9);
  \node[orange!50!black] at (4.3,3.6)
    {$\mathrm{TrFl}_n^{> 0} \;=\; \mathrm{FlDr}_n^{> 0}$};

    \fill[region, orange!50, draw=orange!80!black] (1.1,0.9) rectangle (7.5,2.8);

    \fill[region, green!10, opacity=0.5, draw=blue!70] (-7,0.1) rectangle (8.3,2.8);

\node[orange!50!black] at (4.3,2.5)
     {MV polytopes};

\node[orange!50!black] at (4.3,1.8)
     {= BZ data };

\node[green!55!black] at (-3.3,2.5) {Generalized permutohedra};
\node[green!55!black] at (-3.3,1.8) {= hyperplane data};

\end{tikzpicture}

\end{center}

\begin{remark}
    An alternate approach to tropicalization of cluster varieties based on positive tropical atlases has been pursued by Goncharov.  In particular, in \cite[Theorem 2.35]{GoncharovShen}, Goncharov-Shen used the work of the third author to give a bijection between tropical points of configuration spaces and MV cycles.  In their work, the edge inequalities enter as the non-negativity of the tropicalization of a potential.
\end{remark}

% It is clear that
% $\mathrm{TrFl}_n\subseteq\mathrm{FlDr}_n$ and
% $\mathrm{TrFl}^{\geq 0}_n\subseteq\mathrm{FlDr}^{\geq 0}_n$.  The first
% inclusion is strict; the dimension of the complete flag Dressian is generally
% larger than the dimension of the tropical complete flag variety.  By contrast,
% combining \cite[Lem.~6.7]{JLLO23} with the main result of \cite{Bor22}, the
% positive complete flag Dressian equals the positive tropical complete flag
% variety.

\section{Subdivisions of polytopes}
\subsection{Subdivisions of GGMS polytopes}

\begin{definition} \label{def:subdiv}
    Let $ V $ be a real vector space and let $ P \subset V $ be a polytope.  A \emph{subdivision} of $ P $ is a collection $ P_1, \dots, P_m \subset P $ of polytopes of the same dimension as $ P $ such that 
\begin{enumerate}
\item For all $ j $, $ \ver(P_j) \subset \ver(P) $
    \item $ P = \bigcup_{j=1}^m P_j $
    \item For all $j \ne k$, $ P_j \cap P_k $ is a proper face of $ P_j$ and of $ P_k$
\end{enumerate}
\end{definition}

In this paper, we will be interested in the following subdivisions:

\begin{itemize}
    \item Coherent subdivisions of the permutohedron into Bruhat interval polytopes.  
    \item Subdivisions of generalized permutohedra into translated scaled Bruhat interval polytopes.
\end{itemize}

We define the latter subdivisions in \Cref{sec:mainresult}. We now discuss coherent subdivisions of the permutohedron into Bruhat interval polytopes.

\subsection{Coherent subdivisions from height functions}

Let $ V $ be a real vector space and let $ P \subset V $ be a polytope.  A \textit{height function} on $ P $ is a map $ H : \ver(P) \rightarrow \R $.  Given a height function $H $, we define the \emph{lifted polytope} to be 
$$
\lift(P;H) := \conv( (v, H(v)) : v \in \ver(P)) \subset V \oplus \R 
$$
Let $ \psi : V^* \oplus \R \rightarrow \R $ denote the support function of $\lift(P;H)$.  That is
$$ \psi(\delta) = \max_{y \in \lift(P;H)} \langle \delta, y \rangle $$
We will be interested in the lower faces of $\lift(P;H)$.  Such lower faces will have a normal vector of the form $ (\tau, -1) $ for some $ \tau \in V^*$.  Given $ \tau \in V^*$, we can define a lower face by
$$
\lift(P;H)_\tau = \{ (x,a) \in \lift(P;H) : \langle \tau, x \rangle - a = \psi((\tau, -1)).\}
$$
We can summarize the situation as follows.

\begin{lemma} \label{lem:LowerVertices}
Fix $ \tau \in V^*$, and fix a vertex $ (u, H(u))$ of $\lift(P;H)_\tau $.

Then, for all $ v \in \ver(P)$, 
    $$
H(v) - \langle \tau, v \rangle \geq H(u) - \langle \tau, u \rangle.
    $$
    This inequality is strict if and only if  $ (v, H(v)) $ does not lie in $\lift(P;H)_\tau $.
\end{lemma}

Let $\pi:\lift(P;H)\to P$ be the projection $(p,h)\mapsto p$. Each $\tau \in V^*$ determines a subpolytope $P_\tau\coloneqq \pi(\lift(P;H)_\tau)$ of $P$. Since the projection covers $P$, there will be finitely many $\tau$ for which $\dim(P_\tau)=\dim P$. 

\begin{definition}
The \textit{coherent subdivision} of $ P $ induced by $ H $ is the  subdivision $P_{\tau_1},\ldots, P_{\tau_m}$, where $\tau_1,\ldots,\tau_m$ are the vectors such that $\dim(P_{\tau_i})=\dim(P)$.  
\end{definition}

% \jb{Remove?}
% It is not immediately clear that there are non-coherent subdivisions. We refer the reader to \cite[Chapter 7]{GKZ94} for more on the subject. 

%When these conditions are satisfied, we will say that $ \ver(P_\tau)$ is the set of vertices of a lower face of $ \lift(P;H)$.

\subsection{Coherent subdivisions from BZ data}
Let $ M_\bullet \in \R^\Gamma$.  The map $ w \mapsto w \rho $ is a bijection from $ W $ to $ \ver(\Pi_n)$, so we may regard a function on $ W $ as a height function on $ \Pi_n$.  Using $ M_\bullet$, we define $H:W\to \mathbb{R}$ by $ H(w) = \sum_{i \in I} M_{w \omega_i}$. The following is the main result of \cite{BEW24}.
\begin{theorem}\label{thm:BIPsubdivisions}
    Let $M_\bullet\in\R^\Gamma$. Consider the subdivision of $\Pi_n$ induced by $H$. The pieces of this subdivision are all Bruhat interval polytopes if and only if $ M_\bullet  \in \mathrm{TrFl}_n^{> 0}$.
\end{theorem}

The height function $H$ is fairly complicated, and this makes it hard to track what pieces appear in the subdivision induced by a given $M_\bullet$. However, it turns out that when $M_\bullet \in \mathrm{TrFl}_n^{> 0}$, we can find a helpful Minkowski decomposition of each of those pieces.

For each $ i = 1, \dots, n-1 $, let $ \Delta_{i,n} = \conv(W \omega_i) $ be the hypersimplex, where $ \omega_i = (1, \dots, 1, 0, \dots 0)$. Note that $ \sum_i \omega_i = \rho$ and so we can express the vertices of the permutohedron as
\begin{equation} \label{eq:decompVertex}
w(\rho)  = \sum_{i=1}^{n-1} w(\omega_i),
\end{equation}
and the entire permutohedron is the Minkowski sum of hypersimplices
$$
\Pi_n = \sum_i \Delta_{i,n}. $$

Moreover, $M_\bullet$ also defines a natural height function on each hypersimplex. Define $H_i:\ver(\Delta_{i,n})\to\R$  by $ H_i(w \omega_i) = M_{w \omega_i}$.

By a straightforward computation, one sees that each vertex of $\lift(\Pi_n;H)$ is also a vertex of $\sum_i \lift(\Delta_{i,n}; H_i)$. However, it is not true that 
$$ \lift(\Pi_n;H) = \sum_i \lift(\Delta_{i,n}; H_i),
$$
since the Minkowski sum of lifted hypersimplices has vertices that project to interior integer points of $\Pi_n$, whereas $\lift(\Pi_n; H)$ only has vertices which project to the vertices of $\Pi_n$. 

The following Lemma shows that, despite this, projecting the lower faces of these two polytopes yields the same subdivision of $\Pi_n$. This result will be a crucial tool in the proof of \Cref{th:main}.

\begin{theorem} \label{thm:LowerSum}
    Let $ M_\bullet \in \mathrm{TrFl}_n^{> 0}$.  Choose $ \tau \in V^* $. Then we have
    $$
    \lift(\Pi_n;H)_{\tau} = \left(\sum_i \lift(\Delta_{i,n};H_i)\right)_{\tau}
    $$
\end{theorem}

 This result also appears in slightly different language as Theorem 4.4.2 of \cite{BEZ21}. We give a direct, self-contained proof here. First, we state some preliminary definitions and results. 
 
 \subsection{Preliminaries}
 
 Throughout this section, we fix $M_\bullet\in \mathrm{TrFl}_n^{> 0}$ and $\tau\in V^*$. 

% Lifting each vertex $v_w$ to height $H(w)$ and taking the lower faces defines the \emph{lower envelope}
% \[
% G(P_\bullet) = \{(x,g(x))\}\big|_{x \in \Pi_n}, \qquad
% g(x) = \min\left\{ \sum_i \lambda_i\, h(w_i) \;:\; \lambda_i \ge 0,\ \sum_i \lambda_i = 1,\ \sum_i \lambda_i v_{w_i} = x \right\}.
% \]

For any subset $ J \subset [n] $, we write $ e_J $ for the indicator vector $ J $.  Note that for $ w \in S_n $, if we set $ J_i = \{w(1), \dots, w(i) \} $, then we have $ e_{J_i} = w \omega_i$.  For this perspective every permutation $ w $ gives a flag $ J_1 \subset \cdots \subset J_{n-1} $ of subsets and we can rewrite (\ref{eq:decompVertex}) as
$$
w(\rho) = \sum_{i=1}^{n-1} w(\omega_i) = \sum_{i = 1}^{n-1} e_{J_i}
$$
It will be useful to generalize this concept.
 
\begin{definition}
A \emph{decomposition} of an integer point $C \in \Pi_n$ is a tuple $D = (J_1,\dots,J_{n-1})$ of subsets of $[n]$ with $|J_i| = i$ and $\sum_{i=1}^{n-1} e_{J_i} = C$; the \emph{height} of such a decomposition is $H(D) = \sum_{i=1}^{n-1} M_{J_i}$. We call $D$ a \emph{flag decomposition} if $J_1 \subset \cdots \subset J_{n-1}$.
\end{definition}

The following is immediate from the definition: 

\begin{lemma}\label{lem:flagdecompositions}
A vertex $w(\rho)$ admits a single decomposition, and that is a flag decomposition. Conversely, a flag decomposition $F$ of a point $C$ implies $C = w(\rho)$ for some $w\in W$ and $H(F) = H(w)$.
\end{lemma}

Rather than prove \Cref{thm:LowerSum} directly, we will prove \Cref{thm:lift-lies-above}. Intuitively, this says that no point of the Minkowski sum of lifted hypersimplices lies below the lift of the permutohedron. We argue below the theorem statement that this suffices.
  
\begin{theorem}\label{thm:lift-lies-above}
Let $D$ be a decomposition of an integer point $C \in \Pi_n$. Then there exists a point $(C,g)\in\lift(\Pi_n;H)$ with
\[
H(D) \ge g.
\]

\end{theorem}
 
\begin{proof}[Proof of \Cref{thm:LowerSum} from \Cref{thm:lift-lies-above}]
      It is straightforward to see that $$\lift(\Pi_n;H)\subseteq \sum_{i=1}^{n-1}\lift(\Delta_{i,n};H_i).$$ To show that they have the same face with normal vector $(\tau,-1)$, it suffices to show that for any point $Q$ of $\sum_{i=1}^{n-1}\lift(\Delta_{i,n};H_i)$, there exists a point $Q' \in \lift(\Pi_n;H)$ projecting to the same point of $\Pi_n$ which lies lower. Explicitly, if $Q=(C,h)$, we want a point $Q'=(C,h')$ of $\lift(\Pi_n;H)$ with $h\geq h'$.

      %Explicitly, if $P=(C,h)$, we want a point $Q=(C,h')$ of $\lift(\Pi_n;H)$ which satisfies $\langle P,(\tau,-1)\rangle \leq \langle Q,(\tau,-1)\rangle$, or equivalently, $h\geq h'$.

      By convexity, it suffices to check this condition on the vertices of $\sum_{i=1}^{n-1}\lift(\Delta_{i,n};H_i)$. Each vertex is of the form $Q=(C, H(D))$, for $C$ an integer vector and $D$ a decomposition of $C$. Thus, we restrict to such points. We can then take $Q'=(C,g)$, the point guaranteed by \Cref{thm:lift-lies-above}, satisfying $H(D)\geq g$. 
  \end{proof}

Our proof of \Cref{thm:lift-lies-above} will proceed by a technical argument relying on two key statistics, the \textit{gap width} and the \textit{flag distortion}, both of which measure how far away a decomposition is from being a flag decomposition.

\begin{definition}\label{def:width}
Let $D = (J_1,\dots,J_{n-1})$ be a non--flag decomposition of $C$, and let $k$ be the least index with $J_k \not\subseteq J_{k+1}$. Let $\omega = |J_k \setminus J_{k+1}| \ge 1$. We will call this the \emph{gap width} of the decomposition $D$.
\end{definition}

 \begin{definition}\label{def:stat}
For a decomposition $D = (J_1,\dots,J_{n-1})$, we define its \textit{flag distortion} to be
\[
\mathsf{N}(D) = \sum_{1 \le p < q \le n-1} \big|J_p \setminus J_q\big|.
\]
Equivalently $\mathsf{N}(D)$ counts the triples $(i,p,q)$ with $p<q$, $i \in J_p$, $i \notin J_q$. It is a nonnegative integer, bounded above by some $\mathsf{N}_{\max}$ depending only on $n$. The flag distortion of $D$ is $0$ if and only if $D$ is a flag decomposition.
\end{definition}

We next define a way to turn a decomposition into two new decompositions, and show that on average, these two new decompositions have smaller flag distortion. We will use this a tool for comparing a decomposition with other decompositions which are closer to being flag decompositions.

\begin{lemma}\label{lem:key}
Let $A, B \subseteq [n]$ with $|B| = |A| + 1$ and $A \not\subseteq B$. Then
\[
M_A + M_B \ \ge\ \min_{b \in B \setminus A} \big( M_{A \cup b} + M_{B \setminus b} \big).
\]
In particular there is some $b \in B \setminus A$ with $M_A + M_B \ge M_{A \cup b} + M_{B \setminus b}$.
\end{lemma}
\begin{proof}
This follows from the tropicalization (note: \emph{positive} tropicalization is not necessary here) of the incidence relation \cite{FH}
\begin{equation}
p_A p_B = \sum_{b \in B \setminus A} \varepsilon_b\, p_{A \cup b}\, p_{B \setminus b}, \qquad \varepsilon_b \in \{\pm 1\}. \label{eq:incidence}
\end{equation}
Since the minimum must occur twice, the tropicalization of each monomial is at least as large as the tropicalization of each other monomial.  
\end{proof}

\begin{definition}\label{def:move}
Let $D = (J_1,\dots,J_{n-1})$ be a non--flag decomposition of $C$. Let $k$ be minimal such that $J_k\nsubseteq J_{k+1}$. Apply Lemma~\ref{lem:key} to $A = J_k$, $B = J_{k+1}$ to obtain $b \in J_{k+1} \setminus J_k$ with
\begin{equation} \label{eq:Minequality}
M_{J_k} + M_{J_{k+1}} \ge M_{J_{k+1} \setminus b} + M_{J_k \cup b}.
\end{equation}

Define two decompositions of $C$,
\[
D_A = (J_1,\dots,J_{k-1},\, J_{k+1}\setminus b,\, J_{k+1},\dots,J_{n-1}), \qquad
D_B = (J_1,\dots,J_k,\, J_k \cup b,\, J_{k+2},\dots,J_{n-1}),
\]
obtained by replacing $J_k$ by $J_{k+1} \setminus b$ (resp.\ $J_{k+1}$ by $J_k \cup b$).

\end{definition}
 
Since $e_{J_k} + e_{J_{k+1}} = e_{J_{k+1}\setminus b} + e_{J_k \cup b}$, $D_A$ and $D_B$ are decompositions of points $C_A, C_B$ with
\begin{equation}
\tfrac12 C_A + \tfrac12 C_B = C. \label{eq:split}
\end{equation}
Moreover, from \Cref{eq:Minequality},
\begin{equation}
H(D) \ \ge\ \tfrac12 H(D_A) + \tfrac12 H(D_B), \label{eq:drop}
\end{equation}
since $H(D) - \tfrac12 H(D_A) - \tfrac12 H(D_B) = \tfrac12\big[(M_{J_k} + M_{J_{k+1}}) - (M_{J_{k+1}\setminus b} + M_{J_k \cup b})\big] \ge 0$.

To prove \Cref{thm:lift-lies-above}, we would like to argue by induction on the flag distortion. Unfortunately, it is possible for $\mathsf{N}(D_A)$ or $\mathsf{N}(D_B)$ to exceed $\mathsf{N}(D)$. However, we will show instead that the move of \Cref{def:move} lowers $\mathsf{N}$ \emph{on average} by exactly the gap width.

\begin{lemma}\label{lem:avgdrop}
Let $D$ be a decomposition with gap width $\omega$. With the notation of Definition~\ref{def:move},
\[
\frac{\mathsf{N}(D_A) + \mathsf{N}(D_B)}{2} = \mathsf{N}(D) - \omega.
\]
\end{lemma}
\begin{proof}
We will compute $\big[\mathsf{N}(D_A) - \mathsf{N}(D)\big] + \big[\mathsf{N}(D_B) - \mathsf{N}(D)\big]$. Recall that $\mathsf{N}$ is a sum of terms, each corresponding to a pair $p < q$. In computing $[\mathsf{N}(D_A) - \mathsf{N}(D)]$, summands corresponding to $p < q$ cancel unless $k \in \{p,q\}$. Similarly, in computing $[\mathsf{N}(D_B) - \mathsf{N}(D)]$, summands corresponding to $p < q$ cancel unless $k+1 \in \{p,q\}$. Recall that we use the letter $b$ for the element in $J_{k+1} \setminus J_k$ which gets shifted around to construct $D_A$ and $D_B$. We will use the notation $\delta_{b,p}$ as an indicator for $b \in J_p$, that is $\delta_{b,p}$ equals $1$ if $b \in J_p$ and $0$ otherwise.
 
First, fix $p < k$. We show that the contribution of $p < k$ to $[\mathsf{N}(D_A) - \mathsf{N}(D)]$ cancels with the contribution of $p < k+1$ to $[\mathsf{N}(D_B) - \mathsf{N}(D)]$. Using $|J_p \setminus (J_{k+1} \setminus b)| = |J_p \setminus J_{k+1}| + \delta_{b,p}$ and $|J_p \setminus (J_k \cup b)| = |J_p \setminus J_k| - \delta_{b,p}$, the relevant contributions sum to
\[
\big(|J_p \setminus J_{k+1}| + \delta_{b,p} - |J_p \setminus J_k|\big) + \big(|J_p \setminus J_k| - \delta_{b,p} - |J_p \setminus J_{k+1}|\big) = 0.
\]
 
Second, fix $k+1 < q$. We show that the contribution of $k+1 < q$ to $[\mathsf{N}(D_A) - \mathsf{N}(D)]$ cancels with the contribution of $k+1 < q$ to $[\mathsf{N}(D_B) - \mathsf{N}(D)]$. Using $|(J_{k+1}\setminus b) \setminus J_q| = |J_{k+1} \setminus J_q| - (1 - \delta_{b,q})$ and $|(J_k \cup b) \setminus J_q| = |J_k \setminus J_q| + (1 - \delta_{b,q})$, the relevant contributions sum to
\[
\big(|J_{k+1}\setminus J_q| - (1-\delta_{b,q}) - |J_k \setminus J_q|\big) + \big(|J_k \setminus J_q| + (1-\delta_{b,q}) - |J_{k+1}\setminus J_q|\big) = 0.
\]
 
Third, consider the contribution of the pair $k < k+1$ to $[\mathsf{N}(D_B) - \mathsf{N}(D)]$:
\[
\big|J_k \setminus (J_k \cup b)\big| - |J_k \setminus J_{k+1}| = 0 - \omega = -\omega.
\]
 
Finally, consider the contribution of the pair $k < k+1$ to $[\mathsf{N}(D_A) - \mathsf{N}(D)]$:
\[
\big|(J_{k+1}\setminus b) \setminus J_{k+1}\big| - |J_k \setminus J_{k+1}| = 0 - \omega = -\omega.
\]
 
Adding the four equations gives $\big[\mathsf{N}(D_A) - \mathsf{N}(D)\big] + \big[\mathsf{N}(D_B) - \mathsf{N}(D)\big] = -2\omega$.
\end{proof}
 
% In particular, the average statistic $\tfrac12(\mathsf{M}(F_A) + \mathsf{M}(F_B)) = \mathsf{M}(F) - \omega$ drops by at least $1$ when applying this move.

\subsection{Proof of Theorem~\ref{thm:lift-lies-above}}

The proof will be based on the following concept.

\begin{definition}
    Let $ C \in \Pi_n $ be an integer point.  A \textit{weighted decomposition} of $ C $ is a multiset $ \mathcal L = \{(a_1, D_1), \dots, (a_m, D_m) \}$ of pairs where 
    \begin{enumerate}
        \item For $ k = 1, \dots, m $, $a_k \in [0,1] $, and $ D_k $ is the decomposition of a point $ C_k \in \Pi_n $.
        \item $ \sum_{k=1}^m a_k = 1$.
        \item $\sum_{k=1}^m a_k C_k = C $.
        
    \end{enumerate}
\end{definition}
Given a weighted decomposition $\mathcal{L}=\{(a_i,D_i)\}_{i=1}^m$, we define its height to be $H(\mathcal{L})=\sum_{k=1}^ma_kH(D_k)$.

\begin{proof}[Proof of \Cref{thm:lift-lies-above}]
Fix a decomposition $D(0)$ of $C$. The general approach of this proof is to use $D(0)$ to construct a convex combination of the vertices of $\lift(\Pi_n;H)$ lying below $(C,H(D(0)))$. To do this, we will repeatedly apply the move of \Cref{def:move}.

Starting with $\mathcal{L}_0 = \{(1,D(0))\}$, we will inductively define weighted decompositions $ \{\mathcal L_t\}_{t=0}^{\infty}$ of $ C $ such that for all $ t \in \mathbb N $ we have 
$$H(\mathcal{L}_{t}) \ge H(\mathcal{L}_{t+1}).$$
In particular, this tells us that $H(\mathcal{L}_0)=H(D(0))$ is greater than or equal to $H(\mathcal{L}_t)$ for all $t\in\mathbb N$.

%We will inductively define multisets of pairs $(a_i, D_i)$ where $a_i\in \mathbb{R}$ and $D_i$ is a decomposition of some point $C_i \in \Pi_n$. We call such a pair a \emph{weighted decomposition}. Our multisets of weighted decompositions will be such that, for each multiset $\mathcal{L}_t=\{(a_1,D_1), \ldots, (a_m, D_m)\}$, we have $\sum_{\ell=1}^m a_\ell C_\ell = C$, and $H(D_0) \ge \sum_{i=1}^m a_\ell H(D_\ell)$.
 
 Given a weighted multiset of decompositions $\mathcal{L}_t = \{(a_\ell, D_\ell)\}_{\ell=1}^m$, form $\mathcal{L}_{t+1}$ by keeping every weighted decomposition with $D_\ell$ a flag decomposition and replacing every other weighted decomposition $(a_\ell, D_\ell)$ by $(\tfrac{a_\ell}{2}, (D_\ell)_A)$ and $(\tfrac{a_\ell}{2}, (D_\ell)_B)$, with $(D_\ell)_A$ and $(D_\ell)_B$ as in Definition~\ref{def:move}. Note that 
\begin{equation}
\sum_{(a_\ell,D_\ell) \in \mathcal{L}_{t+1}} a_\ell = 1, \qquad
\sum_{(a_\ell,D_\ell) \in \mathcal{L}_{t+1}} a_\ell C_\ell = C, \qquad
H(\mathcal{L}_t) \ \ge\  H(\mathcal{L}_{t+1}), \label{eq:invariant}
\end{equation}
The first equation is immediate, the second follows from \eqref{eq:split} and the third from \eqref{eq:drop}.
 
Let $\Phi_t = \sum_{(a_\ell,D_\ell) \in \mathcal{L}_t} a_\ell\, \mathsf{N}(D_\ell)$. We call this the potential function. Note that flag decompositions contribute $0$ to the potential. Let $W_t = \sum_{D_\ell \text{ non-flag}} a_\ell$ be the total non--flag weight. Every non--flag decomposition $D$ has $\mathsf{N}(D) \ge 1$, so $\Phi_t \ge W_t$. Also, $\mathsf{N}(D) \le \mathsf{N}_{\max}$, so $\Phi_t \le \mathsf{N}_{\max} W_t$. When we apply the move of \Cref{def:move} to a non--flag weighted decomposition $(a_\ell, D_\ell) \in \mathcal{L}_t$ of width $\omega_\ell \ge 1$, its contribution to the next potential $\Phi_{t+1}$ is $\tfrac{a_\ell}{2}\big(\mathsf{N}((D_\ell)_A) + \mathsf{N}((D_\ell)_B)\big) = a_\ell(\mathsf{N}(D_\ell) - \omega_\ell) \le a_\ell \mathsf{N}(D_\ell) - a_\ell$, with the first equality following from Lemma~\ref{lem:avgdrop}.
 
Summing over the weighted decompositions in $\mathcal{L}_t$ which are not flag decompositions,
\[
\Phi_{t+1} \ \le\ \Phi_t - W_t \ \le\ \Phi_t - \frac{\Phi_t}{\mathsf{N}_{\max}} \ =\ \Phi_t\left(1 - \frac{1}{\mathsf{N}_{\max}}\right).
\]
By induction, $\Phi_t \le \mathsf{N}(D(0))\big(1 - \mathsf{N}_{\max}^{-1}\big)^t$. This tends to $0$ as $t\to \infty$. Since $W_t \le \Phi_t$, $W_t \to 0$ as $t\to \infty$ as well.
 
% We consider 

% \begin{equation}\label{eq:convexhull} g=\lim_{t\to\infty}\left( \sum_{\substack{(a_k, D_k)\in\mathcal{L}_t \\ D_k \textnormal{ a flag decomposition}}} a_kH(D_k)\right).\end{equation}

We consider $g=\lim_{t\to \infty} H(\mathcal{L}_t)$, which converges since $H(\mathcal{L}_t)$ is clearly bounded below and decreasing by \Cref{eq:invariant}. Moreover, $H(D(0))\geq g$. Using the fact that $W_t\to 0$ and the definition of $H(\mathcal{L}_t)$, we have that $(C,g)$ lies in the convex hull of the vertices of $\lift(\Pi_n;H)$.  Thus, the point $(C,g)$ of the lifted permutohedron lies below the point $(C,H(D(0)))$. This is precisely the desired result.

\end{proof}

\section{Main result}\label{sec:mainresult}

\begin{definition} \label{def:GGMSBIS}
    We say that a generalized permutohedron $P $ of dimension $n-1$ has an \emph{active interval subdivision} if there is a collection $ J_1, \dots, J_m \subset S_n$ of Bruhat intervals such that
\begin{enumerate}
    \item Each $ J_k $ is of full rank.
    \item Each $ J_k$ is an active interval for  $P $, i.e. there exist $\lambda_k, \nu_k $ satisfying \Cref{def:active}.
    \item If we let 
    $$ P_k = \conv( w \lambda_k + \nu_k : w \in J_k) $$
    then $ P_1, \dots, P_m $ give a subdivision of $P$.
\end{enumerate}
\end{definition}

Such subdivisions are illustrated in the top row of \Cref{fig:1} for $n=3$ and in \Cref{fig:A3} for $n=4$.

We can now precisely state our main theorem.

\begin{theorem} \label{th:main}
    A generalized permutohedron is an MV polytope if and only if it has an active interval subdivision.  Moreover, when this is the case, the Bruhat intervals are the same as those which arise in the coherent subdivision of the permutohedron coming from the associated height function.
\end{theorem}

Let $ P $ be a generalized permutohedron with hyperplane datum $ M_\bullet $ and vertices $\mu_\bullet$.  Let $H : W \rightarrow \R $ be the resulting function  which gives us a coherent subdivision of the permutohedron.  The following Lemma provides a useful connection between the height function and the MV polytope.

\begin{lemma} \label{lem:Hw}
The height function and the GGMS polytope are related by 
$$
H(w) = \langle \mu_w , w \rho \rangle. $$
\end{lemma}

\begin{proof}
We have
$$ \langle \mu_w , w\rho \rangle = \sum_{i \in I} \langle \mu_w , w \omega_i \rangle = \sum_{i \in I} M_{w\omega_i} = H(w). $$
\end{proof}

Let $ [u,v] $ be a Bruhat interval.

\begin{theorem} \label{th:ActiveToLowerFace}
If $ [u,v]$ is active, then $ [u,v] $ is the set of vertices of a lower face of $\lift(\Pi_n; H)$.
\end{theorem}

\begin{proof}
Let $ \lambda, \nu $ be as in \Cref{def:active}.

Then we see that for $ w \in [u,v]$, we have by Lemma \ref{lem:Hw}, 
$$
H(w) = \langle \mu_w, w \rho \rangle = \langle w \lambda + \nu, w \rho \rangle = \langle \lambda, \rho \rangle + \langle \nu, w \rho \rangle
$$
and thus
$$H(w) - \langle \nu, w\rho \rangle  = \langle \lambda, \rho \rangle =  H(u) - \langle \nu, u \rho \rangle.$$

On the other hand, if $ w \notin [u,v]$, then 
$$
\langle \mu_w - w\lambda - \nu, w \rho \rangle > 0 
$$
and so the same computation gives
$$
H(w) - \langle \nu, w\rho \rangle >  \langle \lambda, \rho \rangle =  H(u) - \langle \nu, u \rho \rangle.$$
Thus the result follows by Lemma \ref{lem:LowerVertices}.
\end{proof}

\begin{theorem} \label{th:LowerFaceToActive}
    Continue with the above setup, but assume that $ M_\bullet $ is a BZ datum.  If $ [u,v] $ is the set of vertices of a lower face of $ \lift(\Pi_n;H)$, then $[u,v]$ is active for $P$.
\end{theorem}

\begin{proof}
    Since $[u,v]$ is the set of vertices of a lower face, there exists $\tau \in X_\R  $ defining this lower face.  By \Cref{thm:LowerSum}, we get $ \lift(\Pi_n;H)_\tau =\left(\sum_i \lift(\Delta_{i,n};H_i)\right)_\tau= \sum_i \lift(\Delta_{i,n};H_i)_\tau$.  Applying \Cref{lem:LowerVertices} to each $ \Delta_{i,n}$, we get for $ i =1, \dots, n-1$ and all $ w \in [u,v]$,
    $$
   M_{w \omega_i} - \langle \tau, w\omega_i \rangle = M_{u \omega_i} - \langle \tau, u \omega_i \rangle. 
    $$
Since $ M_{w \omega_i} = \langle \mu_w, w \omega_i \rangle$, we can rewrite
$$
\langle  \mu_w - \tau, w\omega_i \rangle = \langle \mu_u - \tau, u \omega_i \rangle 
$$
and hence
$$
\langle w^{-1}(\mu_w - \tau), \omega_i \rangle = \langle u^{-1}( \mu_u - \tau), \omega_i \rangle 
$$

Since $ \{\omega_i \} $ forms a basis for $(\R^n_0)^*$, we conclude that $$ w^{-1}(\mu_w - \tau) = u^{-1}(\mu_u - \tau).$$

Let $ \lambda = u^{-1}(\mu_u - \tau) $.  Then we see that for all $ w \in [u,v]$, we have
$$
\mu_w = w u^{-1}(\mu_u -\tau) + \tau = w\lambda + \tau.
$$

If $ w \notin [u,v]$, then we can apply Lemma \ref{lem:LowerVertices} to $ \Pi_n $ to obtain
$$
H(w) - \langle \tau, w \rho \rangle > H(u) - \langle \tau, u \rho \rangle
$$
which by the same computation as in the proof of Theorem \ref{thm:activediagonals} implies that 
$$
\langle \mu_w - w \lambda - \tau, w\rho \rangle > 0,
$$
as desired.
\end{proof}

\begin{proof}[Proof of Theorem \ref{th:main}]
Let $ M_\bullet $ be a BZ datum and let $ P $ be the associated MV polytope.  By \Cref{thm:BIPsubdivisions}, the height function $H $ induces a subdivision of $ \Pi_n $ into Bruhat interval polytopes.  By Theorem \ref{th:LowerFaceToActive}, each of these Bruhat intervals is active in $P $.  Thus, $ P$ has a subdivision into translated scaled Bruhat interval polytopes each indexed by an active Bruhat interval.

Conversely, let $ M_\bullet $ be the hyperplane datum of a generalized permutohedron $ P $.  Assume that $P $ has an active interval subdivision.  By Theorem \ref{th:ActiveToLowerFace} each of these Bruhat intervals indexes a piece of the coherent subdivision of $ \Pi_n$ given by $ H$. By Theorem \ref{thm:BIPsubdivisions}, this means that $ M $ must lie in the positive flag Dressian and thus $P $ is an MV polytope.
\end{proof}

\section*{Statement on use of AI}

Theorem 4.8 was proven by a recursive argument. We described the recursion we wanted to use to Claude and let it work out the details. We then carefully checked its details, making a number of key simplifications to the presentation (though effectively keeping the mathematical structure). We also used AI for some help with figures and proofreading of the document. 

\printbibliography
\end{document}